\documentclass[11pt,a4paper]{article}
\usepackage[margin=29mm]{geometry}
\usepackage{amsmath,amssymb,amsthm,mathtools}
\usepackage[colorlinks=true,linkcolor=blue,citecolor=blue,urlcolor=blue]{hyperref}
\usepackage{microtype}
\usepackage{tikz}
\usetikzlibrary{decorations.pathreplacing}
\newtheorem{theorem}{Theorem}
\newtheorem{proposition}{Proposition}
\newtheorem{lemma}{Lemma}
\theoremstyle{remark}
\newtheorem*{remark}{Remark}
\newcommand{\CH}{\mathbb{C}H}
\newcommand{\HH}{\mathbb{H}}
\newcommand{\RR}{\mathbb{R}}
\newcommand{\CC}{\mathbb{C}}

\newcommand{\su}{\mathfrak{su}}

\newcommand{\grad}{\operatorname{grad}}
\newcommand{\id}{\operatorname{Id}}

\newcommand{\tr}{\operatorname{tr}}
\DeclareMathOperator{\diag}{diag}
\theoremstyle{plain}
\newtheorem*{fact}{Fact}
\title{Separation of variables on pseudo-K\"ahler manifolds of\\ constant holomorphic sectional curvature}

\author{Alexey V. Bolsinov$^{1}$\qquad Holger R. Dullin$^{2}$\\[3pt]
Vladimir S. Matveev$^{3}$\qquad Yury A. Nikolayevsky$^{4}$}
\date{}
\begin{document}
\maketitle
\begin{center}
\small
$^1$Department of Mathematical Sciences, Loughborough University, LE11 3TU, UK\\
\href{mailto:A.Bolsinov@lboro.ac.uk}{A.Bolsinov@lboro.ac.uk}\quad ORCID: \href{https://orcid.org/0000-0001-6435-5810}{0000-0001-6435-5810}\par\smallskip
$^2$School of Mathematics and Statistics, University of Sydney, Australia\\
\href{mailto:Holger.Dullin@sydney.edu.au}{Holger.Dullin@sydney.edu.au}\quad ORCID: \href{https://orcid.org/0000-0001-6617-196X}{0000-0001-6617-196X}\par\smallskip
$^3$Institut f\"ur Mathematik, Friedrich Schiller Universit\"at Jena, 07737 Jena, Germany\\
\href{mailto:vladimir.matveev@uni-jena.de}{vladimir.matveev@uni-jena.de}\quad ORCID: \href{https://orcid.org/0000-0002-2237-1422}{0000-0002-2237-1422}\par\smallskip
$^4$Department of Mathematical and Physical Sciences, La Trobe University,\\
Melbourne, Victoria, 3086, Australia\\
\href{mailto:y.nikolayevsky@latrobe.edu.au}{y.nikolayevsky@latrobe.edu.au}\quad ORCID: \href{https://orcid.org/0000-0002-9528-1882}{0000-0002-9528-1882}
\end{center}

\begin{abstract}

We describe the regular real separating coordinates for the geodesic Hamilton--Jacobi equation on a pseudo-K\"ahler manifold of real dimension $2n\ge4$ and constant nonzero holomorphic sectional curvature $4K$. In every signature exactly $n$ coordinates are ignorable. The other $n$ give an orthogonal separation on a totally real space form of curvature $K$.  We give both blocks of the inverse metric explicitly in terms of a labelled tree and determine exactly when two such trees give locally isometric separations. Different choices at a one-dimensional leaf can produce nonconjugate abelian algebras of Killing fields.
\end{abstract}

\section{Introduction}

The problem of describing separating coordinates on spaces of constant curvature goes back to Eisenhart \cite{Eisenhart1934}, who solved it in low dimensions in the Riemannian case. The problem, as understood by Eisenhart and many subsequent authors, notably Kalnins and Miller \cite{Kalnins_book,KalninsMiller1986}, was to write down the metric in all coordinates in which the geodesic Hamilton--Jacobi equation separates and to express the Cartesian coordinates in terms of the separating ones. For nonzero curvature these are the Cartesian coordinates of the ambient flat space of one dimension higher. For the solution of the orthogonal separation problem in arbitrary dimension and signature see \cite{Kalnins_book,BKM2025}.

Some of the coordinates occurring in the answer have a much longer history. Ellipsoidal coordinates played a central role in Jacobi's integration of the geodesic equations on an ellipsoid \cite{Jacobi} and in Neumann's study of the motion of a particle on a sphere in a quadratic potential \cite{Neumann}.

We consider the analogous problem for a pseudo-K\"ahler manifold $(\widehat M_K,\widehat g,I)$ of signature $(2p,2q)$ and constant holomorphic sectional curvature $4K$. We write $n=p+q\ge2$ and work locally at regular points. If $K=0$, the curvature tensor vanishes and the problem is the classical one for a flat metric, with no relation to the complex structure.  
 Our results concern $K\ne0$.

Boyer, Kalnins and Winternitz initiated the study of this problem for complex hyperbolic space $\CH^n$ and its compact dual $\CC P^n$ in \cite{BKW1983,BKW1985}.
In  \cite{BKW1985}, they  established a one-to-one correspondence between orthogonal separations on the round sphere $S^n$ and separations on $\CC P^n$ with $n$ ignorable coordinates. The geometry of this correspondence is particularly simple. After choosing Cartesian axes adapted to the spherical separation, write a unit representative of a projective point as
\[
 z_j=y_j e^{i\theta_j},\qquad \sum_{j=0}^n y_j^2=1 .
\]
The common phase disappears on passing to $\CC P^n$. The $n$ relative phases give the ignorable coordinates, and the remaining coordinates are separating coordinates on the sphere of the $y_j$. Kalnins and Miller \cite{KalninsMiller1986} gave a classification and a recursive construction of the separating coordinates on $S^n$.

\subsection*{Reduction to a real space form}
Let us recall what is meant by separation in this problem. A complete integral of the geodesic Hamilton--Jacobi equation on an $N$-dimensional manifold is sought in the form
\[
 W(x,t;c,q)=\sum_{i=1}^{m}W_i(x^i;c,q)+\sum_{a=1}^{r}q_a t_a,
 \qquad m+r=N .
\]
Here $p_i=\partial W/\partial x^i$ and $q_a=\partial W/\partial t_a$ are the momenta. The mixed derivative matrix of $W$ with respect to the coordinates and the $N$ parameters $(c,q)$ must be nonsingular. The $t_a$ are ignorable, i.e., the metric is independent of them. We consider real regular additive separation, up to the usual equivalence of separating coordinates, and use standard representatives in the sense of \cite{BF1980,CR2007}. Here $N=2n$. We use $q$ also for the list of ignorable momenta when no confusion with the signature can arise.

\begin{theorem}[Structure of a separation]\label{structure}
Let $K\ne0$. Every regular separation on $\widehat M_K$ has precisely $n$ ignorable coordinates. In standard coordinates $(x^1,\ldots,x^n,t_1,\ldots,t_n)$ the inverse metric has the form
\begin{equation}\label{blocks}
 \widehat g^{-1}=
 \begin{pmatrix}G_x&0\\0&V(x)\end{pmatrix},
 \qquad G_x=\diag(g_x^{11}(x),\ldots,g_x^{nn}(x)).
\end{equation}
The subscript $x$ indicates that the components of $g^{-1}$ are taken in the separating coordinates $x$, as opposed to the coordinates $u$ introduced below.
Both blocks have size $n$ and signature $(p,q)$. The Killing fields $Y_a=\partial_{t_a}$ commute and span a Lagrangian distribution. The leaves $t=\mathrm{const}$ are totally geodesic and totally real. Their metric $g$, with inverse $G_x$, has constant sectional curvature $K$ and separates orthogonally in $x$.

The separation admits $n$ commuting $Y_a$-invariant Killing tensors $\widehat K_\ell$ of type $(2,0)$, with $\widehat K_1=\widehat g^{-1}$, of the form
\begin{equation}\label{KT}
 \widehat K_\ell=\begin{pmatrix}K_\ell&0\\0&h_\ell\end{pmatrix},
 \quad K_\ell^{ii}=\rho_{\ell i}g_x^{ii},\quad K_\ell^{ij}=0\quad(i\ne j).
\end{equation}
The $K_\ell$ form a basis of the Killing--St\"ackel algebra of the horizontal separation. The matrix $(\rho_{\ell i})$ is invertible. The entries of $h_\ell$ are potential additions for the entries of $V$.
\end{theorem}

For Riemannian metrics the geometric assertions were established in \cite[Theorems~1 and~4]{BDMN2026} (the four-dimensional case is essentially due to Boyer, Kalnins and Winternitz \cite{BKW1983,BKW1985}). The additional difficulty in indefinite signature is that the general separation form may contain essential coordinates with lightlike gradients. These gradients lie in the distribution spanned by the Killing fields corresponding to the ignorable coordinates. The main new step in Theorem~\ref{structure} is to exclude such null essential coordinates.

\subsection*{Reformulation using one Killing tensor}
Start with a metric \eqref{blocks} on a complex space form, with $g$ a real space form admitting orthogonal separation in $x$. To decide whether $(x,t)$ separate, it suffices to find \emph{one} $t$-independent Killing tensor
\[
 \widehat L=\diag(L,h),\qquad
 L^{ii}=\rho_i g_x^{ii},\qquad L^{ij}=0\quad(i\ne j),
 \qquad \rho_i\ne\rho_j\quad(i\ne j).
\]
The eigenvalues here are those of $Lg$. Necessity follows by taking a generic constant linear combination in \eqref{KT}. Sufficiency follows from the potential equations proved in Section~\ref{potentials}. Thus the problem is to determine all second blocks which admit such an extension of a horizontal Killing tensor.

\subsection*{From a real separation to a complex space form}
Write $M_K$ for the horizontal real space form. The orthogonal separations on $M_K$ in arbitrary signature are described by Bolsinov, Konyaev and Matveev in \cite{BKM2025}. That paper gives the labelled trees, the transformation to flat or generalised flat coordinates, the St\"ackel matrices and the Killing tensors. Much of the technical work had already been done in \emph{Applications of Nijenhuis geometry III} \cite{BKMIII}, in the study of Frobenius pencils and their coordinates. The observation in \cite{BKM2025} was that the equations governing orthogonal separation in constant curvature reduce to the system solved in \cite{BKMIII}. The flat construction thus also gives the real separation formula after the appropriate change of geometric interpretation.

Our use of \cite{BKMIII} goes a step further. We use its pro-Frobenius coordinates $u^1,\ldots,u^n$ as generators of the commuting Killing fields. Given the real metric in separating coordinates $x$, put $J=(\partial u^a/\partial x^i)$ and set
\begin{equation}\label{answer}
 V=(JG_xJ^{\mathsf T})^{-1},\qquad
 \omega=\sum_a du^a\wedge dt_a .
\end{equation}
Equations \eqref{blocks} and \eqref{answer} double the dimension. This construction is related to the local normal forms for K\"ahler metrics admitting a Hamiltonian $2$-form \cite{ACG2006} and for c-projectively equivalent metrics \cite{BMR}. Compatibility with $x$ means that the entries of $V$ admit potential additions for the horizontal Killing tensors. Equivalently, each coordinate hypersurface $x^i=\mathrm{const}$ must be affine in $u$.

We show that every separation is obtained in this way. Theorems~\ref{sep} and~\ref{conv} give the formulas and the precise freedom in choosing $u$. Theorem~\ref{equiv} classifies the resulting separations up to local isometry. Of the four operations in \cite[Section~1.2]{BKM2025} describing equivalence on the real space form, only (A)--(C) are needed after doubling. In particular, a change of parameter at a one-dimensional leaf must now be affine. Let $\langle\,\cdot,\cdot\,\rangle_{\mathbb C}$ denote the nondegenerate Hermitian form on $\mathbb C^{n+1}$ defining the projective model of $\widehat M_K$. The fields $Y_a$ span an abelian subalgebra of the special unitary Lie algebra of this form. Even for the same horizontal separation, changing a polynomial at a one-dimensional leaf can change its conjugacy class. In Section~\ref{masatrees} we list labelled trees realising all $n+2$ conjugacy classes of maximal abelian subalgebras of $\su(n,1)$. Each class occurs for at least two inequivalent separations.

\section{Proof of Theorem~\ref{structure}}\label{standard}
\subsection{The standard separation form}
We recall the general form of Benenti and Francaviglia \cite{BF1980}, using \cite[Theorems~1 and~3, (2.1)--(2.4)]{CR2007}. Split the $m$ essential coordinates into $m_1$ non-null coordinates $x^i$ and $m_0$ null coordinates $y^\mu$, where nullity refers to the gradient. Denote the full list by $z=(x,y)$. In standard coordinates $(x,y,t)$,
\begin{equation}\label{standardform}
 \widehat g^{-1}=\begin{pmatrix}
 D&0&0\\0&0&B\\0&B^{\mathsf T}&C
 \end{pmatrix},
 \qquad B^{\mu a}=\varphi^\mu(z)\theta_\mu^a(y^\mu)
 \quad\text{(no sum over $\mu$)} .
\end{equation}
Here $D$ is diagonal and nonsingular. The separated relations are
\[
 \sum_{\ell=1}^{m} S_{A\ell}(z^A)c_\ell
 =\begin{cases}
 p_i^2+\phi_i(x^i,q)&(z^A=x^i),\\
 2p_{y^\mu}\sum_a\theta_\mu^a(y^\mu)q_a+\phi_\mu(y^\mu,q)&(z^A=y^\mu).
 \end{cases}
\]
The matrix $S$ is invertible, each $\phi_A$ is quadratic in $q$, and $c_1$ is twice the geodesic Hamiltonian. Thus $\varphi^\mu$ is the entry of the first row of $S^{-1}$ corresponding to $y^\mu$.

For completeness, in the flat case the same relations give the general local description by imposing zero curvature on the nonsingular metric obtained from $c_1$. Equivalently one can start in Cartesian coordinates with the separable Killing algebras of \cite[Theorem~2]{CR2007}. The essential coordinate hypersurfaces are orthogonal to the common normal eigenvectors, and the ignorable coordinates are flow parameters of the commuting fields. In the orthogonal case \cite[Theorem~1.1]{BKM2025} gives the explicit forest parametrisation. The following exclusion of null coordinates uses $K\ne0$.

\subsection{Exclusion of null essential coordinates}\label{jacobisection}
We use $R(X,Y)=[\nabla_X,\nabla_Y]-\nabla_{[X,Y]}$. Every local Killing field on $\widehat M_K$ preserves $I$. Indeed, for non-null $X$ the Jacobi operator $Z\mapsto\widehat R(Z,X)X$ singles out $\RR IX$ by the simple eigenvalue $4K\widehat g(X,X)$, the other eigenvalues being $0$ and $K\widehat g(X,X)$. The local flow preserves the sign by continuity. Hence $A=\widehat\nabla Y$ commutes with $I$ for every Killing field $Y$.

\begin{lemma}\label{null}
No null hypersurface of $\widehat M_K$ admits a Killing field which is nonvanishing and normal along the hypersurface.
\end{lemma}
\begin{proof}
Suppose $Y$ is such a field along $\Sigma$. For $X,Z$ tangent to $\Sigma$, skew-adjointness of $A$ gives
\[
 0=\widehat g(Y,[X,Z])=-2\widehat g(AX,Z).
\]
Thus $A(T\Sigma)\subseteq\RR Y$. Both $Y$ and $IY$ are tangent to $\Sigma$. Since $AIY=IAY$, we get $AY=0$ along $\Sigma$. 
Recall that the flow of a Killing field $Y$ preserves the Levi-Civita connection. Hence
\[
 0=(\mathcal L_Y\widehat\nabla)_X Z
   =\widehat R(Y,X)Z+(\widehat\nabla_X A)Z .
\]
Thus $\widehat\nabla_X A=\widehat R(X,Y)$ and, in particular, $\widehat\nabla_Y A=0$.
Differentiating $AY=0$ along $X$ tangent to $\Sigma$ now gives
\[
 0=\widehat\nabla_X(AY)=\widehat R(X,Y)Y+A^2X
   =3K\widehat g(X,IY)IY .
\]
Indeed $A^2X=0$, and the last equality follows from the complex space form curvature formula. Hence $IY\in(T\Sigma)^\perp=\RR Y$, a contradiction.
\end{proof}

If $m_0>0$, fix a regular level $y^\mu=c$. By \eqref{standardform}, along this level
\[
 \operatorname{grad}_{\widehat g}\,y^\mu=\varphi^\mu(z)Y,\qquad
 Y=\sum_a\theta_\mu^a(c)\partial_{t_a}.
\]
The coefficients defining $Y$ are now constants. Thus $Y$ is a Killing field normal to the entire null hypersurface, contradicting Lemma~\ref{null}. Consequently $m_0=0$.

\subsection{Existence of ignorable coordinates}
If $r=0$, the metric is diagonal. In definite signature this is impossible by \cite[Theorem~2]{BDMN2026}, based on \cite[Propositions~3.1--3.2]{gauduchon2020non}. We give the algebraic argument for indefinite signature.

Let $e_i$ be a pseudo-orthonormal frame proportional to the coordinate vectors and set $\omega_{ij}=\widehat g(Ie_i,e_j)$. For four distinct indices a diagonal metric satisfies $\widehat R_{ijkl}=0$, since $\widehat\nabla_{\partial_i}\partial_j$ lies in the span of $\partial_i,\partial_j$ for $i\ne j$. The complex space form formula therefore gives
\[
 \omega_{jk}\omega_{il}-\omega_{ik}\omega_{jl}
              -2\omega_{ij}\omega_{kl}=0 .
\]
Permuting indices yields
\begin{equation}\label{four}
 \omega_{ij}\omega_{kl}=-\omega_{ik}\omega_{jl}
                        =\omega_{il}\omega_{jk}.
\end{equation}
As $\omega^n\ne0$, we may number the frame so that $\omega_{12}\omega_{34}\cdots\omega_{2n-1,2n}\ne0$. Applying \eqref{four} to any two of these pairs shows that every off-diagonal entry is nonzero. For $n\ge3$ the ratios $\omega_{1k}/\omega_{2k}$, $k=3,4,5$, are pairwise negatives of one another, which is impossible.

In signature $(2,2)$ order the signs as $+,+,-,-$. The K\"ahler form is self-dual or anti-self-dual, as is seen in a pseudo-orthonormal frame adapted to $I$. Hence for some $\delta=\pm1$,
\[
 (\omega_{34},\omega_{24},\omega_{23})
 =\delta(\omega_{12},\omega_{13},-\omega_{14}).
\]
Equation \eqref{four} implies $\omega_{12}^2=-\omega_{13}^2=-\omega_{14}^2$, again impossible. Thus $r>0$.

\subsection{The dimensions of the two blocks}
Let $\mathcal V_0$ be spanned by the $Y_a=\partial_{t_a}$ and let $\mathcal H=\mathcal V_0^\perp$. Both distributions are nondegenerate by \eqref{standardform} with $m_0=0$. The horizontal leaves $t=\mathrm{const}$ are totally geodesic, since reflection across each leaf in the $t$ coordinates is an isometry.
Put $\omega=\widehat g(I\,\cdot,\cdot)$. We claim that $\omega(Y_a,Y_b)=0$. Write $A_Y=\widehat\nabla Y$ for a Killing field $Y$ among the $Y_a$. Since $\mathcal L_Y I=0$, $A_Y$ commutes with $I$. For two such fields $Y,Z$, invariance of the connection gives $\mathcal L_Y A_Z=0$, hence
\[
 [A_Y,A_Z]=\widehat\nabla_Y A_Z=\widehat R(Y,Z),
\]
where the last equality is the Killing field identity with $R(X,Y)=[\nabla_X,\nabla_Y]-\nabla_{[X,Y]}$. Taking the real trace after multiplication by $I$ gives
\[
 0=\tr(I[A_Y,A_Z])=\tr(I\widehat R(Y,Z))=4(n+1)K\omega(Y,Z)
\]
by the complex space form formula. Hence $I\mathcal V_0\subseteq\mathcal H$.

For $X,Z\in\mathcal H$, the vector $\widehat R(X,Z)X$ is horizontal. The curvature formula implies
\[
 \omega(X,Z)IX\in\mathcal H.
\]
If $\omega|_{\mathcal H}$ were nonzero at a point, $IX$ would be horizontal for every $X$ outside the kernel of this restriction, and hence for all horizontal $X$. Then $\mathcal V_0$ would also be $I$-invariant, contradicting $I\mathcal V_0\subseteq\mathcal H$ and $r>0$. Thus $I\mathcal H\subseteq\mathcal V_0$. This proves $m=r=n$ and $I\mathcal H=\mathcal V_0$. Both blocks have the same signature. Restricting the curvature tensor to $\mathcal H$ gives sectional curvature $K$ by the Gauss equation.

Solving the standard relations for $c_\ell$ gives the commuting integrals
\begin{equation}\label{stack}
 c_\ell=\sum_i K_\ell^{ii}(x)p_i^2+
             \sum_{a,b}h_\ell^{ab}(x)q_aq_b,\qquad
 \sum_\ell S_{i\ell}(x^i)c_\ell=p_i^2+\phi_i(x^i,q).
\end{equation}
Here $K_\ell^{ii}=(S^{-1})_{\ell i}$, so the matrix of eigenvalues is invertible. Setting the ignorable momenta equal to zero gives the orthogonal horizontal separation. The following calculation proves the remaining assertion of Theorem~\ref{structure}.

\begin{remark}[Ambient Cartesian coordinates]
The second part of Eisenhart's problem also has an explicit answer.
Let $Y(x)\in\RR^{n+1}$ be the generalised flat coordinates of
\cite[Section~1.4]{BKM2025}, with ambient scalar product $\langle\, ,\,\rangle$
normalised by $\langle Y,Y\rangle=1/K$. Then $y=rY(x)$ are Cartesian
coordinates on the real cone. Doubling this construction gives the complex
Cartesian coordinates on $\CC^{n+1}$ by
\[
 Z=r e^{\mathrm i\theta}
 \exp\!\Bigl(\mathrm i\sum_{a=1}^n t_a A_a\Bigr)Y(x),
 \qquad A_a y=\grad_{\!G}(r^2u^a(x)),
\]
where $u^a$ are the generators of \eqref{answer} and $G$ is the cone
metric in Section~\ref{conesection}. The separating coordinates $(x,t)$
determine the line $[Z]$, while $r$ and $\theta$ give the radius and common phase.

Indeed, in the Hessian coordinates \eqref{cone} the fields
$F_a=\grad_G U^a$, $0\le a\le n$, commute, being coordinate fields in the
dual coordinates. By \eqref{linear} they are linear in $U$, so their
Jacobian matrices $C_a$ are constant and commute. The Hessian identity gives
$\nabla^G F_a=\tfrac12 C_a$. Thus the connection matrix in the $U$-frame
along $F_b$ is $-\tfrac12 C_b$, since the ordinary derivative of $F_b$
is $C_b$ and the connection is torsion-free. Consequently each $C_a$ is
parallel, as it commutes with all these connection matrices. In Cartesian
coordinates $y$ the $F_a$ are therefore affine, and homogeneity makes them
linear. Their matrices $A_a$ commute and are self-adjoint.
At $r=1$ the projection of $A_aY$ onto $Y^\perp$ is $\grad_g u^a$.
Hence $\mathrm i A_a$ induces $I\grad_g u^a=\partial_{t_a}$ along the real
section, which proves the formula by integration of the commuting flows.
\end{remark}

\subsection{Killing tensors and compatible potentials}\label{potentials}
For a horizontal Killing tensor $K_\ell$ write $L_\ell=K_\ell g$ for its associated endomorphism. A function $W$ is a \emph{compatible potential} for a family of these tensors if each one-form $L_\ell^*dW$ is closed, or equivalently if locally there exist functions $W_\ell$ with $dW_\ell=L_\ell^*dW$.

\begin{lemma}\label{bracket}
Suppose $\widehat g^{-1}$ and a family of contravariant Killing tensors have $t$-independent block diagonal matrices with horizontal blocks $g^{-1},K_\ell$ and vertical blocks $(V_{ab}),(h_\ell^{ab})$, respectively. Then $K_\ell$ are Killing tensors for $g$ and each $V_{ab}$ is a compatible potential for them.
\end{lemma}
\begin{proof}
Write $W_1(q)=V_{ab}q_aq_b$, $W_\ell(q)=h_\ell^{ab}q_aq_b$, summing over repeated indices. The Killing tensor equation is
\[
 \{g^{ij}p_ip_j+W_1(q),K_\ell^{ij}p_ip_j+W_\ell(q)\}=0.
\]
The cubic terms in $p$ give the horizontal Killing equation. With $\{x^i,p_j\}=\delta^i_j$, the remaining terms give
\[
 2\sum_{i,j}p_i\big(K_\ell^{ij}\partial_j W_1(q)
                 -g^{ij}\partial_j W_\ell(q)\big)=0 .
\]
Comparing coefficients of $p_iq_aq_b$ gives $dh_\ell^{ab}=L_\ell^*dV_{ab}$.
\end{proof}

For the diagonal horizontal tensors of \eqref{stack} these equations become, without summation over $i$,
\begin{equation}\label{potadd}
 \partial_i h_\ell^{ab}=\rho_{\ell i}\partial_i V_{ab},
 \qquad \rho_{\ell i}=K_\ell^{ii}/g_x^{ii}.
\end{equation}
These are the potential addition equations. To see the precise criterion, put $X_i=\partial/\partial x^i$ and, for $i\ne j$, set
\[
 a_{ij}=\partial_{x^j}\log |g(X_i,X_i)|,\qquad
 \mathcal L_{ij}W=X_iX_jW+a_{ij}X_iW+a_{ji}X_jW .
\]

The Killing equations give $X_j\rho_{\ell i}=(\rho_{\ell i}-\rho_{\ell j})a_{ij}$. Thus the closedness conditions for \eqref{potadd} are
\[
 (\rho_{\ell i}-\rho_{\ell j})\mathcal L_{ij} V_{ab}=0.
\]
A single invariant tensor with pairwise distinct horizontal eigenvalues therefore implies $\mathcal L_{ij}V_{ab}=0$ for all $i\ne j$. Conversely, given the horizontal separation, these equations make \eqref{potadd} integrable for every member of its Killing--St\"ackel algebra. Take $h_1=V$. For $j\ne i$,
\[
 X_j\Big(\sum_\ell S_{i\ell}h_\ell^{ab}\Big)
 =\frac{X_jV_{ab}}{g_x^{jj}}\sum_\ell S_{i\ell}K_\ell^{jj}=0 .
\]
Thus multiplication by $S$ gives exactly \eqref{stack}. This proves the one-tensor criterion in the introduction.

\section{Doubling the dimension}
\subsection{Hessian coordinates and the K\"ahler metric}
Let $u=(u^1,\ldots,u^n)$ be local coordinates on a pseudo-Riemannian manifold $(M,g)$. Write $B=(g_{ab})$ for the covariant metric in these coordinates and $H=(g^{ab})=B^{-1}$. Following \cite[Definition 5 and Lemma 8.1]{BKMIII}, we call $u$ \emph{pro-Frobenius coordinates} with parameter $K$ if
\begin{equation}\label{pf}
 g_{ab}=\frac{\partial^2 F}{\partial u^a\partial u^b},\qquad
 g^{ab}=b^{ab}+\sum_c a^{ab}_c u^c-4Ku^au^b
\end{equation}
for a local function $F$ and constants $b^{ab},a^{ab}_c,K$. The parameter $K$ is constant. The conditions \eqref{pf} imply that $g$ has constant sectional curvature $K$, as follows from the Fact below. For $K=0$ these are \emph{Frobenius coordinates}. The first condition means that $g$ is Hessian for the flat connection $D$ with affine coordinates $u$, or equivalently that $Dg$ is totally symmetric. Both conditions are invariant under affine changes of $u$.

\begin{fact}[{\normalfont Shima \cite[Prop.~3.6, Cor.~3.1--3.2]{Shima2007} and Donaldson \cite[Sect.~5.2, Lemma~5]{Donaldson2005}}]

Let $g$ be Hessian in the coordinates $u$. On $M\times\RR^n$ put
\begin{equation}\label{lift}
 \widehat g=\sum_{a,b}g_{ab}\,du^a du^b+
                  \sum_{a,b}g^{ab}\,dt_a dt_b,\qquad
 \omega=\sum_a du^a\wedge dt_a .
\end{equation}
Then $(\widehat g,\omega)$ is pseudo-K\"ahler. Its holomorphic sectional curvature is constant and equal to $4K$ if and only if $u$ is pro-Frobenius with parameter $K$.

The sections $t=\mathrm{const}$ are totally geodesic, totally real and isometric to $(M,g)$. In the constant curvature case $g$ has sectional curvature $K$. The fields $\partial_{t_a}$ are commuting holomorphic Killing fields with generators $u^a$, i.e., $\iota_{\partial_{t_a}}\omega=-du^a$.

\end{fact}

Shima and Donaldson assume positive definiteness. The curvature calculation
underlying the Fact is purely algebraic in the metric, its inverse and its
derivatives, and the same proof applies in arbitrary signature.

In horizontal coordinates $x$, the matrix of the inverse metric in $u$ is $JG_xJ^{\mathsf T}$. Inverting \eqref{lift} gives \eqref{blocks} and \eqref{answer}.
In particular, the second block of the inverse metric is $B(u(x))$, the \emph{covariant} matrix of the real metric in $u$. In terms of the dual affine coordinates this reads
\[
 V_{ab}:=B_{ab}(u(x))=g^{-1}(dy_a,dy_b),
 \qquad dy_a=B_{ac}du^c.
\]
We call a pro-Frobenius system $u$ \emph{compatible with the separation $x$} if every $V_{ab}$ is a compatible potential. We fix the horizontal separation $x$ and seek all such systems $u$ up to invertible affine transformations. Proposition~\ref{real} reduces the original separation problem to this question, which Theorems~\ref{sep} and~\ref{conv} answer.

\begin{proposition}\label{real}
A compatible system $u$ on $M_K$ gives a separation on $\widehat M_K$ by \eqref{lift}. Conversely every regular separation on $\widehat M_K$ is locally of this form.
\end{proposition}
\begin{proof}
For the direct assertion use the Fact and the potential equations in Section~\ref{potentials}. Conversely take the coordinates supplied by Theorem~\ref{structure}. Since the fields $Y_a$ preserve both $I$ and $\widehat g$, they preserve $\omega$.
The forms $-\iota_{Y_a}\omega$ are closed. Choose local generators $u^a$ with

\[
 du^a=-\iota_{Y_a}\omega .
\]
These functions are independent by nondegeneracy of $\omega$ and are constant on the vertical leaves. They are therefore coordinates on the real section. Since $\grad u^a=-IY_a$, the vertical metric is the Gram matrix of the horizontal gradients. Thus $\widehat g$ and $\omega$ have exactly the form \eqref{lift}.

Finally, the horizontal metric $B$ is Hessian in $u$. Indeed, $I\partial_{u^a}=B_{ab}Y_b$ and $IY_b=-H^{bc}\partial_{u^c}$. The vertical fields $B_{ab}Y_b$ commute because their coefficients are independent of $t$. Vanishing of the Nijenhuis torsion of $I$ on $\partial_{u^a},\partial_{u^b}$ now gives
\[
 \partial_{u^a}B_{bc}=\partial_{u^b}B_{ac}.
\]

By the Fact, $u$ is pro-Frobenius with parameter $K$. Compatibility follows from Lemma~\ref{bracket}.\end{proof}

\section{The labelled tree and the classification}\label{main}
\subsection*{The tree data}
We recall the tree description of \cite[Theorem 1.1]{BKM2025} in our curvature convention. At each vertex $\alpha$ of a rooted tree put $m_\alpha\ge1$ variables $x_\alpha^i$, with $\sum m_\alpha=n$, and a real polynomial $P_\alpha$ of degree at most $m_\alpha+1$. Set
\[
 \chi_\alpha(z)=\prod_i(z-x_\alpha^i)
 =z^{m_\alpha}-\sum_{k=1}^{m_\alpha}\sigma_{\alpha k}z^{m_\alpha-k},
 \qquad \Delta_{\alpha i}=\chi'_\alpha(x_\alpha^i).
\]
At the root the coefficient of degree $m_\alpha+1$ is $-4K$. An edge from a child $\beta$ to its parent $\alpha$ bears a real label $\lambda_\beta$ satisfying
\[
 P_\alpha(\lambda_\beta)=0,\qquad
 [z^{m_\beta+1}]P_\beta=P'_\alpha(\lambda_\beta).
\]
Here $[z^j]P$ denotes the coefficient of $z^j$ in the polynomial $P$.
If two children of the same parent have the same label, the derivative there vanishes. Put $w_{\rm root}=1$ and $w_\beta=w_\alpha\chi_\alpha(\lambda_\beta)$. Restrict to domains where the diagonal entries
\begin{equation}\label{base}
 g_x^{\alpha i,\alpha i}=\frac{P_\alpha(x_\alpha^i)}{w_\alpha\Delta_{\alpha i}}
\end{equation}
are finite and nonzero, with $p$ positive and $q$ negative entries, with distinct variables in each block. This is the inverse of the real metric $g$ of curvature $K$. We denote the matrix in \eqref{base} by $G_x$.

At a one-dimensional leaf the contribution to the covariant metric is $w\,dx^2/P(x)$, and no other term depends on $x$. We allow the replacement
\begin{equation}\label{D}
 P(x)=ax^2+bx+c\ \longmapsto\
 \widetilde P(\xi)=a\xi^2+\widetilde b\xi+\widetilde c,\qquad
 \widetilde P(\xi(x))=\xi'(x)^2P(x),\quad \xi'\ne0 .
\end{equation}
The last equation is solved locally by quadrature on intervals with matching signs. This is operation (D) of \cite[Section 1.2]{BKM2025}. It preserves the horizontal coordinate lines.

\begin{theorem}[Direct construction]\label{sep}
Let $x$ be an orthogonal separation on $M_K$ of arbitrary signature $(p,q)$, $K\ne0$. Choose a tree presentation \eqref{base}, allowing the changes \eqref{D} independently at the one-dimensional leaves. Then
\begin{equation}\label{treeu}
 u^{\alpha k}=w_\alpha\sigma_{\alpha k},
 \qquad 1\le k\le m_\alpha ,
\end{equation}
are compatible pro-Frobenius coordinates. The metric \eqref{lift} has signature $(2p,2q)$ and holomorphic sectional curvature $4K$. Its geodesic Hamilton--Jacobi equation separates in $(x,t)$, with inverse metric \eqref{answer} and $n$ ignorable coordinates $t_a$.
\end{theorem}

\begin{theorem}[Converse]\label{conv}
Every regular real separation on a pseudo-K\"ahler manifold of signature $(2p,2q)$ and constant holomorphic sectional curvature $4K\ne0$, $p+q=n\ge2$, is obtained in standard coordinates by Theorem~\ref{sep} from the induced orthogonal separation on a real section of signature $(p,q)$ and curvature $K$.

Fix a tree presentation \eqref{base} of the horizontal separation. If the tree has no one-dimensional leaves, every compatible pro-Frobenius system differs from \eqref{treeu} by an invertible affine transformation. In general the only additional freedom is to make the changes \eqref{D} independently at the one-dimensional leaves before applying \eqref{treeu}.

For the comparison of separations we allow permutations and separate reparametrisations of the horizontal coordinates and affine changes of the ignorable coordinates.
\end{theorem}

\begin{remark}[Uniqueness for fixed tree parameters]
Compatibility depends only on the coordinate hypersurfaces, so it is unchanged by a separate reparametrisation of each $x^i$. If we fix the parameters $x^i$ in \eqref{base}, the system \eqref{treeu} is characterised, up to an invertible affine transformation, by compatibility and the additional condition
\[
 \frac{\partial^2 u^a}{(\partial x^i)^2}=0\qquad\text{for all }a,i .
\]
Indeed, at a one-dimensional leaf the only generator depending on its variable $x$ is $w x$, with $w$ independent of $x$ and nonzero. After \eqref{D} it becomes $w\xi(x)$. The condition above forces $\xi''=0$, so the reparametrisation is affine. Since $w$ is affine in the generators by \eqref{affine} at $s=-1$, this changes the system only by an affine transformation. Without the additional condition a nonlinear choice of $\xi$ gives a genuinely different compatible system.
\end{remark}

The equivalence of the resulting separations is settled in Section~\ref{equivsection}. The main point in the converse is to apply the comparison in \cite[Section~7.3]{BKMIII} to a single metric.

\section{Proofs of Theorems~\ref{sep} and~\ref{conv}}

\subsection{Recovering the affine connection from the potentials}
We first show how the potentials determine the connection $D$ whose affine coordinates are $u$. In this subsection $K\ne0$.

\begin{lemma}\label{jets}
Let $u$ be pro-Frobenius, let $\nabla$ denote the Levi-Civita connection and set $T=D-\nabla$. The span $\mathcal V$ of the entries of $B$ has dimension $n+1$ and contains no nonzero constant. At every point $p$ the map $W\mapsto(W(p),dW(p))$ from $\mathcal V$ to $\RR\oplus T_p^*M_K$ is an isomorphism. Every $W\in\mathcal V$ satisfies
\begin{equation}\label{jetsystem}
 (\nabla^2W)(X,Y)=-3\,dW(T_XY)+8K g(X,Y)W .
\end{equation}
\end{lemma}
\begin{proof}
Write $T_XY=T(X,Y)$. The Hessian condition implies that $g(T_XY,Z)$ is totally symmetric. In $u$-coordinates,
\begin{equation}\label{der}
 D_X B=-2BT_X,\qquad (D_XH)B=2T_X .
\end{equation}
The connection dual to $D$ with respect to $g$ is $\nabla-T$. It is flat, since in $u$ its connection matrix is $B^{-1}dB$. Adding the two flatness equations for $\nabla\pm T$ gives
\[
 [T_X,T_Y]=-R(X,Y).
\]
As $R(X,Z)Y=K(g(Z,Y)X-g(X,Y)Z)$, applying this identity to $[T_X,T_Z]Y$ yields
\begin{equation}\label{alg}
 T_X T_Y=T_{T_XY}-K X\otimes Y^\flat+K g(X,Y)\id .
\end{equation}
Here $Y^\flat=g(Y,\cdot)$. We keep $K$ in the formulas to display the cancellation of the curvature terms.

For clarity, differentiate $BH=\id$ twice in affine coordinates. Using \eqref{der} and the second derivative of \eqref{pf} gives
\begin{align*}
 H(D^2 B)(X,Y)
 &=4(T_XT_Y+T_YT_X)-(D^2H)(X,Y)B\\
 &=4(T_XT_Y+T_YT_X)
       +4K(X\otimes Y^\flat+Y\otimes X^\flat)\\
 &=8T_{T_XY}+8K g(X,Y)\id ,
\end{align*}

where the last equality follows from \eqref{alg}. Taking entries in the fixed affine frame and using \eqref{der}, we find
\[
 (D^2W)(X,Y)=-4\,dW(T_XY)+8K g(X,Y)W .
\]
As $D^2W=\nabla^2W-dW(T)$ this gives \eqref{jetsystem}. Along any curve this system determines $(W,dW)$ by a linear ordinary differential equation. Thus the first jet map is injective, and \eqref{jetsystem} excludes nonzero constants.

For surjectivity, a linear relation on all the first jets at $p$ would give
$cB+D_X B=0$ there. By \eqref{der}, $2T_X=c\id$. Hence $[T_X,T_Y]=0$ for every $Y$, so $R(X,Y)=0$ for every $Y$. Nonzero constant curvature and $n\ge2$ imply $X=0$, and then $c=0$.
\end{proof}

Since the differentials span the cotangent space, \eqref{jetsystem} recovers $T$, and hence $D$, from $g$ and the functions in $\mathcal V$. In fact the potentials modulo constants suffice. Taking the trace-free part in $X,Y$ recovers $T$ up to $g\otimes Z$. Total symmetry after lowering the last index removes this ambiguity, since $g_{ij}Z_k=g_{ik}Z_j$ implies $(n-1)Z_k=0$ by contraction.

\subsection{The geometric meaning of compatibility}
\begin{lemma}\label{mixed}
A pro-Frobenius system $u$ is compatible with $x$ if and only if every hypersurface $x^i=\mathrm{const}$ is an open subset of an affine hyperplane in $u$.
\end{lemma}
\begin{proof}
For $i\ne j$ orthogonality gives $2\nabla_{X_i}X_j=a_{ij}X_i+a_{ji}X_j$. Thus $\mathcal L_{ij}W=0$ is equivalent to
\[
 (\nabla^2W)(X_i,X_j)=-3\,dW(\nabla_{X_i}X_j).
\]
Comparing with \eqref{jetsystem} and applying Lemma~\ref{jets} proves that compatibility is equivalent to
\begin{equation}\label{mix}
 D_{X_i}X_j=2\nabla_{X_i}X_j=a_{ij}X_i+a_{ji}X_j,\qquad i\ne j .
\end{equation}
Write $D_{X_i}X_j=C^k_{ij}X_k$ and $G_i=g(X_i,X_i)$. The Hessian identity $(D_{X_j}g)(X_i,X_i)=(D_{X_i}g)(X_j,X_i)$ reads
\[
 X_jG_i=G_iC^i_{ij}-G_jC^j_{ii},\qquad i\ne j.
\]
It follows that \eqref{mix} is equivalent to $C^k_{ij}=0$ whenever $k\notin\{i,j\}$, including $i=j$. This says exactly that each coordinate hypersurface is totally geodesic for $D$, as asserted.
\end{proof}

\subsection{Passage to a flat metric}\label{conesection}
To bring the problem into the setting of \cite{BKMIII}, take the cone
\[
 G=K^{-1}dr^2+r^2g=-\frac{ds^2}{4Ks}-sg,\qquad s=-r^2<0 .
\]
Our sign for $s$ makes the new edge weight $-s$. The cone is flat by the usual quadric realisation $Y\mapsto rY$ with $\langle Y,Y\rangle=1/K$. The inverse cone metric is $\diag(-4Ks,-G_x/s)$, so $(s,x)$ are orthogonal separating coordinates. Equivalently, adjoin a new root of size one with polynomial $P_0(z)=-4Kz$ and attach the old root to it at label $0$. The new root polynomial is linear, and its derivative at zero is the leading coefficient $-4K$ prescribed at the old root.

For any pro-Frobenius system $u$ set
\begin{equation}\label{cone}
 U^0=s,\qquad U^a=-su^a,\quad 1\le a\le n .
\end{equation}
In these coordinates the inverse cone metric is homogeneous linear:
\begin{equation}\label{linear}
 G^{00}=-4KU^0,\qquad G^{0a}=-4KU^a,\qquad
 G^{ab}=-b^{ab}U^0+a^{ab}_cU^c .
\end{equation}
Indeed, the term $-4Ksu^au^b$ from differentiating the radial factors cancels the quadratic term in $-sg^{ab}$. The Hessian potential is
\[
 \Phi(U)=-sF(-U^1/s,\ldots,-U^n/s)-\frac{s\log(-s)}{4K}.
\]
Differentiating twice gives $-s g_{ab}du^a du^b-ds^2/(4Ks)$. Thus $U$ is a Frobenius system on the cone. Conversely, if coordinates of the form \eqref{cone} are Frobenius, restriction to the affine hyperplane $s=-1$ gives the Hessian condition for $g$. There $G^{ab}=g^{ab}+4Ku^au^b$ is affine in $u$, proving \eqref{pf}.

Under \eqref{cone} a hyperplane $c_0+c_a u^a=0$ lifts to $c_0 U^0-c_aU^a=0$, and $s=\mathrm{const}$ is itself affine. Conversely, intersection with $s=-1$ recovers the original hyperplanes. By Lemma~\ref{mixed}, the precise condition to impose on the flat cone is therefore that all the coordinate hypersurfaces of $(s,x)$ be affine in $U$. This argument avoids any use of Lemma~\ref{jets} at zero curvature.

\subsection{Application of the flat construction}
The enlarged tree satisfies conditions (i)--(iii) of \cite[Section 4]{BKMIII}. Theorem~4 and formula (36) there give Frobenius coordinates for the cone, namely
\[
 U^0=s,\qquad U^{\alpha k}=-s\,w_\alpha\sigma_{\alpha k}.
\]
Indeed, the new root contributes the factor $\chi_0(0)=-s$ at every old vertex. These coordinates are common to the whole flat pencil obtained by varying the admissible polynomials. We need only the member $G^{-1}$. Restriction to $s=-1$ gives the pro-Frobenius coordinates \eqref{treeu}.

For any vertex of the enlarged tree, denote its weight by $W_\alpha$, so $W_0=1$ and $W_\alpha=-sw_\alpha$ at an old vertex. The identity
\begin{equation}\label{affine}
 W_\alpha\chi_\alpha(z)=W_\alpha z^{m_\alpha}
                  -\sum_k U^{\alpha k}z^{m_\alpha-k}
\end{equation}
shows inductively that all weights are affine in $U$, since each child weight is obtained by evaluating the left side at its edge label. Putting $z$ equal to a fixed value of a block coordinate gives the equation of the corresponding hyperplane. Its coefficient of $U^{\alpha m_\alpha}$ is $-1$. Thus \eqref{treeu} is compatible. The Fact gives holomorphic sectional curvature $4K$, and the two mutually inverse matrices in \eqref{lift} have the same inertia. For each fixed $q$ the potential $\sum V_{ab}q_aq_b$ admits the additions \eqref{potadd}. Multiplying by $S$ as in Section~2 gives the separated relations \eqref{stack}. Solving for $p_i$ gives a complete integral by quadrature since $(\partial p_i/\partial c_\ell)=\diag(1/(2p_i))S$ is invertible where all $p_i\ne0$. The $t$-part contributes the identity matrix in the parameters $q_a$. This argument applies after every admissible change \eqref{D} and proves Theorem~\ref{sep}.\hfill$\square$

\subsection{Proof of Theorem~\ref{conv}}
By Proposition~\ref{real} the generators form a pro-Frobenius system on the real section. By Lemma~\ref{bracket} its potentials are compatible with the induced orthogonal separation. Choose a tree for this separation by \cite[Theorem~1.1]{BKM2025}. It remains to compare the given generators with \eqref{treeu}.

We now use the argument of \cite[Section 7.3]{BKMIII}. There the pair of flat metrics and the simple spectrum of their ratio serve to derive conditions (A)--(C) following (50) in Section~6.2. In our problem the coordinate hyperplanes and the Hessian property give precisely these conditions. We include the comparison to make clear why no hypothesis on a second metric is required.

\paragraph{Step 1. Comparing the two affine connections.}
Lift an arbitrary compatible system $v$ by \eqref{cone}. Let $\mathcal D$ be the flat affine connection of its lift and $\mathcal D^0$ that of the tree coordinates above. In this paragraph $X_I$ ranges over the coordinate fields of $(s,x)$, and $A_{IJ}=X_J\log|G(X_I,X_I)|$ for $I\ne J$. Both systems are Hessian for $G$ and have affine coordinate hypersurfaces. By the last calculation in Lemma~\ref{mixed},
\[
 \mathcal D_{X_I}X_J=\mathcal D^0_{X_I}X_J
 =A_{IJ}X_I+A_{JI}X_J\quad(I\ne J).
\]
Both diagonal derivatives are multiples of $X_J$. The tree coordinates are affine in each variable separately, so
\[
 \mathcal D^0_{X_J}X_J=0,\qquad \mathcal D_{X_J}X_J=d_JX_J.
\]
Subtracting the two curvature equations gives, for $I\ne J$,
\begin{equation}\label{diff}
 0=(R^{\mathcal D}-R^{\mathcal D^0})(X_I,X_J)X_J
   =(X_I d_J)X_J+d_J A_{IJ}X_I .
\end{equation}
The terms $d_J A_{JI}X_J$ cancel. Since $X_I,X_J$ are independent, \eqref{diff} gives $X_I d_J=0$ and $d_J A_{IJ}=0$. Thus $d_J$ depends only on its own variable and vanishes if $A_{IJ}$ is nowhere zero for some $I\ne J$. If there is a second variable in the same block, $A_{IJ}=1/(x^J-x^I)$ for that pair. If the block has a child, taking $I$ in the child gives $A_{IJ}=1/(x^J-\lambda)$ with the appropriate edge label. In particular the radial variable has $A_{I0}=1/s$. Hence only one-dimensional leaves can have $d_J\ne0$.

In particular, if there are no one-dimensional leaves, then $\mathcal D=\mathcal D^0$. The two lifted systems are affine coordinates for the same connection and hence differ by a constant invertible affine transformation. Both have first coordinate $s$, so restriction to $s=-1$ gives $v=Au+b$ with $A$ invertible. This proves uniqueness in this case.

\paragraph{Step 2. Choosing parameters at the one-dimensional leaves.}
At each such leaf change $x$ to $\xi(x)$ satisfying $\xi''=d_J\xi'$, $\xi'\ne0$. Then $\mathcal D_{\partial_\xi}\partial_\xi=0$. All mixed formulas keep their form. The tree functions obtained by replacing $x$ by $\xi$ therefore give affine coordinates of $\mathcal D$. Indeed, they are separately affine and have the same coordinate hyperplane property by \eqref{affine}. More explicitly, on two distinct variables of the same block they satisfy
\[
 X_I X_J U=(X_I U-X_J U)/(x^J-x^I)
\]
by symmetry and separate affinity. For an ancestor $J$ of $I$, differentiating the factor $\lambda-x^J$ in $X_I U$ gives $X_I X_J U=A_{IJ}X_I U$. For incomparable vertices the mixed derivative is zero. These are exactly the mixed equations for $\mathcal D$-affine functions. The Jacobian is invertible by the block triangular form and the Vandermonde determinant in each block. Hence these new functions and the lifted $v$ differ by an invertible affine map.

The equation for $\xi$ determines it up to $\xi\mapsto a\xi+b$, $a\ne0$, for a given connection $\mathcal D$. It remains to determine which changes of leaf parameter are admissible.

\paragraph{Step 3. Determining the leaf polynomials.}
Set $\widetilde P(\xi)=\xi'(x)^2P(x)$. The weight $W$ at the leaf is unchanged, and the only new affine coordinate depending on $\xi$ is $W\xi$. Thus
\[
 G^{-1}(d(W\xi),d(W\xi))
 =W\widetilde P(\xi)+\xi^2G^{-1}(dW,dW)
\]
is affine in $\xi$, since $G^{-1}$ is affine in the lifted $v$. The corresponding expression for the original tree is affine in $x$. Differentiating each twice gives $\widetilde P''=P''=-2G^{-1}(dW,dW)/W$. Thus $\widetilde P$ is a polynomial of degree at most two with the prescribed quadratic coefficient, exactly as in \eqref{D}. Conversely, every such admissible change gives a compatible system by Theorem~\ref{sep}. Restricting to $s=-1$ yields an affine change of the horizontal generators. Under $u\mapsto Au+b$ the change $t\mapsto A^{-\mathsf T}t$ preserves \eqref{lift}. Together with Proposition~\ref{real} this completes the proof.\hfill$\square$

\section{Classification up to local isometry}\label{equivsection}
Two separations are equivalent if a local isometry identifies their standard
coordinates up to the changes allowed in Theorem~\ref{conv}. We compare
the tree data \emph{after} the choices at the one-dimensional leaves have
been made. The regular coordinate domains are understood locally, so the
coordinate changes below must identify open subsets of the prescribed domains.

\begin{theorem}\label{equiv}
Two labelled trees in Theorem~\ref{sep} give equivalent separations if and
only if their data are related by operations (A), (B) and (C) of
\cite[Section~1.2]{BKM2025}. These are permutations within blocks, affine
changes within blocks as specified below, and renumberings of the vertices.
\end{theorem}

In operation (B) one replaces every variable of a block $\alpha$ of size $m$
by $\widetilde x^i=ax^i+b$, $a\ne0$, and sets
\[
 \widetilde P_\alpha(z)=a^{m+1}P_\alpha((z-b)/a),\qquad
 \widetilde\lambda_\beta=a\lambda_\beta+b
 \quad\text{for each child $\beta$ of $\alpha$}.
\]
One also multiplies $P_\gamma$ by $a^m$ at every strict descendant $\gamma$
of $\alpha$. All other labels remain unchanged.

\begin{proof}
These operations preserve the horizontal metric by \eqref{base}. For (B),
\[
 \widetilde\chi_\alpha(z)=a^m\chi_\alpha((z-b)/a).
\]
Thus the new generators in this block are linear combinations of the old
ones and $w_\alpha$, which is affine in $u$ by \eqref{affine} at $s=-1$.
All descendant weights acquire the factor $a^m$. Hence in each of (A)--(C)
we have $\widetilde u=Au+c$ with $A$ constant and invertible. Taking
$\widetilde t=A^{-\mathsf T}t$ gives an isometry by \eqref{lift}.

Conversely, an isometry identifying the separations identifies their
ignorable Killing algebras and restricts to an isometry of horizontal
leaves. It preserves the K\"ahler form up to sign, since the simple
Jacobi eigenspace in Section~\ref{jacobisection} determines $I$ up to sign. Indeed, the
sign is constant by linearity in the tangent vector and local continuity.
Pulling back $d\widetilde u^a=-\iota_{\widetilde Y_a}\widetilde\omega$,
we obtain, after a permutation of the essential coordinates,
\[
 \widetilde u(f_1(x^1),\ldots,f_n(x^n))=Au(x)+c
\]
for a constant invertible matrix $A$. Each generator in \eqref{treeu} is
affine in each variable separately, since the weight and the elementary
symmetric function involve disjoint sets of variables. Differentiating
twice in $x^i$ gives
$f_i''\,\partial_{\widetilde x^i}\widetilde u=0$.
The Jacobian of $\widetilde u$ is invertible, so every $f_i$ is affine.

For clarity, we recover the labels directly. For $i\ne j$ put
$D_{ij}=\partial_j\log|g_{ii}|$ in the horizontal coordinates.
By \eqref{base}, $D_{ij}$ and $D_{ji}$ are both nonzero exactly when
$i,j$ belong to the same block. Only $D_{ij}$ is nonzero exactly when
the block of $j$ is a strict ancestor of that of $i$. Since
$D_{ij}=f_j'\widetilde D_{ij}$, this recovers the blocks and the rooted
tree up to (A) and (C). Within a block we have
\[
 \frac1{x^j-x^i}=\frac{f_j'}{f_j(x^j)-f_i(x^i)},
\]
so the affine maps agree throughout that block. Apply (B) to absorb these
maps. In the resulting common coordinates, for $i$ in a child $\beta$
and $j$ in its parent, $D_{ij}=1/(x^j-\lambda_\beta)$ determines the
edge label. All weights now agree, and \eqref{base} determines each
polynomial. This proves necessity.
\end{proof}

\section{Maximal abelian subalgebras in the complex hyperbolic case}\label{masatrees}

Recall that $\su(n,1)$ has precisely $n+2$ conjugacy classes of maximal
abelian subalgebras (MASAs) under $\mathrm{SU}(n,1)$
\cite[Theorem~5.1]{ORWZ1990}. See also \cite{ORW1993,WOR1994}.
Two are Cartan subalgebras. The other $n$ classes are distinguished by
the dimension $d=1,\ldots,n$ of the subspace of nilpotent elements.

Every one of these MASAs is realised, up to conjugacy, by the ignorable
Killing fields of Theorem~\ref{sep}. We list the simplest choices of
labelled trees for $\CH^n$, normalising $K=-1$.

\begin{enumerate}
\item \emph{Compact Cartan subalgebra.} Take a single vertex of dimension
$n$ with $P(z)=4\prod_{j=0}^n(z-\lambda_j)$ and $n+1$ distinct real roots.
\item \emph{Noncompact Cartan subalgebra.} Take the same one-vertex tree
with $n-1$ distinct real roots and a pair of nonreal conjugate roots.
\item \emph{Non-Cartan MASA with nilpotent subspace of dimension $d$.}
Take a one-dimensional root with $P_0(z)=4z^2$ and $n-1$ one-dimensional
leaves, all attached at $0$. Assign $P(z)=1$ to $d-1$ leaves and
$P(z)=4z$ to the remaining $n-d$ leaves.
\end{enumerate}

\begin{center}
\begin{tikzpicture}[x=1cm,y=1cm, every node/.style={font=\small},
 vertex/.style={circle,draw,minimum size=6mm,inner sep=0pt,line width=.6pt},
 edgevalue/.style={fill=white,inner sep=1.2pt,font=\footnotesize}]
 \node[vertex,label=above:{$4z^2$}] (R) at (0,1.55) {$1$};
 \foreach \i/\x/\pol in {A/-4/1,B/-1.25/1,C/1.25/4z,D/4/4z}{
   \node[vertex,label=below:{$\pol$}] (\i) at (\x,0) {$1$};
   \draw[->,semithick] (\i) -- node[edgevalue,pos=.4] {$0$} (R);
 }
 \node at (-2.625,0) {$\cdots$};
 \node at (2.625,0) {$\cdots$};
 \draw[decorate,decoration={brace,mirror,amplitude=4pt}]
 (-4.55,-.86)--(-.7,-.86) node[midway,below=5pt] {$d-1$ constant leaves};
 \draw[decorate,decoration={brace,mirror,amplitude=4pt}]
 (.7,-.86)--(4.55,-.86) node[midway,below=5pt] {$n-d$ linear leaves};
\end{tikzpicture}

\small The numbers inside the vertices give their dimensions.

\end{center}

All $n$ non-Cartan classes thus occur for the same horospherical
separation on $\HH^n$, with
$g=dr^2+e^{2r}\sum_{j=1}^{n-1}dv_j^2$.

\paragraph{Different separations for the same MASA.}
Every MASA occurs for at least two separations inequivalent under local
isometries. For either Cartan class, vary the root configuration within
the indicated reality type up to real affine transformations.
For the non-Cartan classes, take instead a two-dimensional root and
$n-2$ one-dimensional leaves, again attached at $0$. For $d=1$ use
$P_0(z)=4z^2(z-1)$ and $n-2$ leaves with $P(z)=4z$. For $2\le d\le n$
use $P_0(z)=4z^3$, with $d-2$ leaves labelled by $-1$ and $n-d$ by $4z$.
In each case the two separations are inequivalent by Theorem~\ref{equiv}.
After conjugating the actions to the same MASA, the corresponding reduced
systems on $\HH^n$ therefore admit distinct orthogonal separations.

\paragraph{Acknowledgements.}
V.~M. was supported by the DFG (project 529233771) and by the Friedrich
Schiller University Jena.
H.~D., V.~M. and Y.~N. were supported by the ARC Discovery grant DP210100951.
The authors gratefully acknowledge the hospitality and support of La Trobe
University and of the Sydney Mathematical Research Institute (SMRI),
including its International Visitor Program.
We also thank the MATRIX Research Institute, Australia, where the research
project was initiated during a Minor Program attended by all four authors.

\paragraph{Declaration of AI use.}
As the references and methods indicate, this paper develops ideas from the
authors' earlier work, much of which predates the use of generative AI in
mathematical research. The general approach, the choice of methods and the
overall plan of the proofs are due to the authors. We used ChatGPT
(Astra~6.3, medium effort) to discuss mathematical arguments and generate
parts of the text. We used Claude Fable~5.2 (maximum effort) to check the
manuscript for mathematical errors. The authors take full responsibility
for the entire paper.

\small
\bibliographystyle{amsplain}
\bibliography{Complex_space_forms_revised}
\end{document}